\documentclass[11pt]{article}

\usepackage[T1]{fontenc}
\usepackage{lmodern,amsmath,amssymb,amsthm}
\usepackage[a4paper,margin=25mm]{geometry}
\usepackage{microtype,enumitem}
\usepackage{authblk}

\usepackage[hidelinks,bookmarks=false]{hyperref}

\setlist[enumerate]{label=\textup{(\roman*)},leftmargin=*}

\newtheorem{theorem}{Theorem}[section]
\newtheorem{lemma}[theorem]{Lemma}
\theoremstyle{remark}
\newtheorem*{remark*}{Remark}

\newcommand{\G}{\Gamma}
\newcommand{\F}{\mathbb F}
\newcommand{\Q}{\mathcal Q}
\newcommand{\C}{\mathcal C}
\newcommand{\mL}{\mathcal L}
\newcommand{\D}{\mathrm{D}}
\newcommand{\tD}{\widetilde{\D}}
\newcommand{\tAlt}{\widetilde{\Alt}}
\newcommand{\Alt}{\mathrm{Alt}}

\DeclareMathOperator{\PG}{PG}
\DeclareMathOperator{\Aut}{Aut}
\DeclareMathOperator{\GL}{GL}

\title{Three new families of distance-regular graphs with unbounded diameter}
\author[a]{Zhi Qiao}
\author[b]{Zheng-Jiang Xia}
\author[c]{Hong-Jun Ge}
\author[c]{Jack H. Koolen
	{\thanks{Corresponding author. \protect \\
	\indent \ \ 
	E-mail: 
    zhiqiao@sicnu.edu.cn (Z. Qiao),
    xzj@mail.ustc.edu.cn (Z.-J. Xia),
    gehj567@gmail.com (H.-J. Ge),
    koolen@ustc.edu.cn (J.H. Koolen).}}}

\affil[a]{School of Mathematical Sciences, Sichuan Normal University, Chengdu, 610068, China}
\affil[b]{School of Finance, Anhui University of Finance and Economics, Bengbu, 233030, China}
\affil[c]{School of Mathematical Sciences, University of Science and Technology of China, Hefei 230026, China}
\date{}

\begin{document}
\maketitle
\begin{abstract}
For each even prime power $q$, we construct three new families of non-vertex-transitive distance-regular graphs with unbounded diameter, which have the same intersection arrays as the dual polar graphs $\D_n(q)$, half dual polar graphs $\D_{n,n}(q)$, and alternating forms graphs $\Alt_n(q)$, respectively. 
We also determine their two vertex orbits. 
\end{abstract}

\section{Introduction}
In 2005, van Dam and Koolen~\cite{DK05} constructed the twisted Grassmann graphs, the first known family of non-vertex-transitive distance-regular graphs with unbounded diameter. 
In this paper, we construct three new families of non-vertex-transitive distance-regular graphs with unbounded diameter, each having two vertex orbits. 
\begin{theorem}\label{thm:main}
Let $q$ be an even prime power and let $n\geq3$. 
\begin{enumerate}
    \item \label{main:i}
    The graph $\tD_n(q)$ is a bipartite distance-regular graph with the same intersection array as the dual polar graph $\D_n(q)$. 
    \item \label{main:ii}
    If $n\geq 4$, then its halved graph $\tD_{n,n}(q)$ is a distance-regular graph with the same intersection array as the half dual polar graph $\D_{n,n}(q)$. 
    \item \label{main:iii}
    If $n\geq 4$, then the graph $\tAlt_n(q)$ is a distance-regular graph with the same intersection array as the alternating forms graph $\Alt_n(q)$. 
\end{enumerate}
In each case, the graph has exactly two vertex orbits. 
\end{theorem}
\begin{remark*}
    \begin{enumerate}
    \item 
    For the construction of $\tD_n(q)$, see Section~\ref{sec:3}. For the construction of $\tAlt_n(q)$, see Theorem~\ref{thm:orb}. 
    \item 
    For the exact vertex orbits of these graphs, see Theorem~\ref{thm:orb}. 
    \item 
    For the intersection numbers of $\tD_n(q)$, $\tD_{n,n}(q)$ and $\tAlt_n(q)$, see \cite[Table~1]{DKT16}. 
    \item
    The Hemmeter graph has the same intersection numbers as $\D_{n}(q)$. 
    When $q$ is an even prime power, they are isomorphic. See \cite[p.~279]{BCN89}. 
    \item 
    Let $\G'=\D_n(q)$ and $r\in V(\G')$. Then $\D_{n,n}(q)$ is the halved graph of $\G'$, and $\Alt_n(q)$ is isomorphic to the subgraph of $\G'_2$ induced on $\G'_n(r)$  (see \cite[Proposition~9.5.11(i)]{BCN89}). 
    When $q$ is an odd prime power, similar relations hold for the Hemmeter graph, the Ustimenko graph and the quadratic forms graph $\operatorname{Qua}_{n-1}(q)$ (see \cite[Theorem~6.1]{CHM08}). 
    See also Lemma~\ref{lem:ary}. 
    \end{enumerate}
\end{remark*}

This paper is organized as follows: 
In Section~\ref{sec:2}, we give notation and preliminary results. 
In Section~\ref{sec:3}, we first give constructions of two families $\Lambda_n(q)$ and $\tD_{n}(q)$ of graphs. 
Then we show that $\Lambda_n(q)$ is isomorphic to $\D_n(q)$ (Theorem~\ref{thm:Dn}) and determine the intersection numbers of $\tD_{n}(q)$. 
In Section~\ref{sec:4}, we study the local structure of $\tD_{n}(q)$ at core and labelled vertices, respectively (Lemmas~\ref{lem:cor} and~\ref{lem:lab}). 
Then we introduce the other two new families of graphs and determine the vertex orbits in Theorem~\ref{thm:orb}. 
Finally, we give a proof of Theorem~\ref{thm:main}. 

\section{Notation and preliminaries}\label{sec:2}
All graphs considered in this paper are finite, undirected and simple. 

Let $\G=(V(\G),E(\G))$ be a connected graph. 
Two vertices $x,y$ are \emph{adjacent} if $\{x,y\}$ is in $E(\G)$, denoted by $x\sim_\G y$, or $x\sim y$. 
The \emph{distance} $d(x,y)=d_\G(x,y)$ between two vertices $x,y\in V(\G)$ is the length of a shortest path between $x$ and $y$ in $\G$. 
The \emph{diameter} $D=D_\G$ is the maximum distance between any two vertices in $\G$. 
For each $x\in V(\G)$, let $\G_i(x)$ be the set of vertices at distance $i$ from $x$ ($0\leq i\leq D$). 
In addition, we define $\G_{-1}(x)=\G_{D+1}(x)=\emptyset$. 
For simplicity, we write $\G(x)=\G_1(x)$. 
For $x\in V(\G)$, the \emph{valency} of $x$ in $\G$ is $|\G(x)|$. 
A graph is \emph{regular} with valency $k$ if $|\G(x)|=k$ for all $x\in V(\G)$. 
The \emph{local graph} of $\G$ at $x$ is the subgraph induced on $\G(x)$. 

For a graph $\G$, the distance-$i$ graph $\G_i$ is the graph with the same vertex set as $\G$ and two vertices are adjacent if and only if they are at distance $i$ in $\G$. 
For a connected bipartite graph $\G$, the two connected components of $\G_2$ are called the \emph{halved graphs} of $\G$. 
If the two halved graphs are isomorphic, then we refer to either as the \emph{halved graph} of $\G$. 

A graph $\G$ with diameter $D$ is called \emph{distance-regular} if there are constants $c_i,a_i,b_i$ $(0\leq i\leq D)$, such that for any vertices $x,y\in V(\G)$ with $d(x,y)=i$, 
\[
c_i=|\G(y)\cap \G_{i-1}(x)|,\qquad a_i=|\G(y)\cap \G_i(x)|,\qquad b_i=|\G(y)\cap \G_{i+1}(x)|. 
\]
We call $c_i,a_i,b_i$ $(0\leq i\leq D)$ the \emph{intersection numbers} of $\G$, and $\{b_0,b_1,\ldots, b_{D-1};c_1,c_2,\ldots, c_D\}$ the \emph{intersection array} of $\G$. 
For more on distance-regular graphs, see \cite{BCN89,DKT16}. 

Let $q$ be a prime power and let $V$ be a finite-dimensional vector space over $\F_q$. 
We write $V^*$ for the dual space of $V$, and $U \leq V$ for $U$ a subspace of $V$. 
The \emph{annihilator} of $U$ is $U^\circ=\{\lambda\in V^*:\lambda|_U=0\}$. 
We call $W$ a \emph{hyperplane} of $U$ if $W\leq U$ and $\dim U-\dim W=1$. 
Let $\PG(V)$ denote the projective space associated with $V$. 
Its \emph{projective points}, \emph{lines} and \emph{planes} are the $1$-, $2$- and $3$-dimensional subspaces of $V$, respectively. 
For a point $p$ and a line $L$, we write $p\in L$ if $p\leq L$. 

A \emph{quadratic form} on $V$ is a map $Q\colon V \to \F_q$ such that $Q(av) = a^2 Q(v)$ and 
\[
B(u,v):= Q(u+v) - Q(u) - Q(v)
\]
is a bilinear form on $V$. 
We call $B$ the \emph{polar form} of $Q$. 
In general, $B(u,u)=2Q(u)$, and $B$ is \emph{symmetric}, that is $B(u,v)=B(v,u)$. 
If $\F_q$ has characteristic $2$, then $B$ is \emph{alternating}, that is $B(u,u) = 0$. 
For $W \subseteq V$, the \emph{orthogonal complement} of $W$ is
\[
W^\perp := \{v \in V : B(v,w) = 0 \text{ for all } w \in W\}.
\]
We call $B$ \emph{non-degenerate} if $V^\perp = \{0\}$. In this case, for $W\leq V$, we have 
\[
\dim W+\dim W^\perp=\dim V. 
\]
For $U,W\leq V$, we write $U\perp W$ for their \emph{orthogonal direct sum}, when $U\cap W=\{0\}$ and $B(u,w)=0$ for $u\in U$ and $w\in W$. 
An \emph{isometry} of $(V,Q)$ is a map $g \in \GL(V)$ satisfying $Q(gv) = Q(v)$ for all $v \in V$. For more on quadratic and bilinear forms, see \cite{G02,T92}. 

Let $q$ be a prime power and $n\geq 2$. 
A subspace $U$ of a quadratic space $(V,Q)$ is \emph{totally singular} if $Q(u)=0$ for every $u\in U$. A $2n$-dimensional quadratic space over $\F_q$ is \emph{hyperbolic} if its polar form is non-degenerate and it contains an $n$-dimensional totally singular subspace. Its maximal totally singular subspaces are called \emph{generators}, and each has dimension $n$. 
The \emph{dual polar graph} $\D_n(q)$ has the generators as its vertices, with two generators adjacent if and only if their intersection has dimension $n-1$. 
It is distance-regular with diameter $n$ and intersection numbers
\begin{equation}\label{int}
c_i=[i]_q,\qquad 
a_i=0,\qquad
b_i=[n]_q-[i]_q=q^i[n-i]_q\qquad (0\leq i\leq n),
\end{equation}
where $[i]_q:=\frac{q^i-1}{q-1}$.
For two generators $M,N$ in $\D_n(q)$, 
\[
d(M,N)=n-\dim (M\cap N),
\]
see \cite[Lemma~11.58]{T92}. For a generator $M$, as $M\leq M^\perp$ and $\dim M=\dim M^\perp=n$, we also have
\[
M^\perp=M. 
\]
The halved graph $\D_{n,n}(q)$ of $\D_n(q)$ is called the \emph{half dual polar graph}. 
The \emph{alternating forms graph} $\Alt_n(q)$ is the graph whose vertices are the $n \times n$ skew-symmetric matrices with zero diagonal over $\F_q$, where two matrices $A$ and $B$ are adjacent if and only if $\operatorname{rank}(A - B) = 2$.
Let $\G=\D_n(q)$ and $x\in V(\G)$. 
Then $\Alt_n(q)$ is isomorphic to the subgraph of $\G_2$ induced on $\G_n(x)$, see \cite[Proposition~9.5.11(i)]{BCN89}. 
For more on these graphs, see \cite[Section~3.1]{DKT16} and \cite[Sections~9.4 and~9.5]{BCN89}. 

\begin{lemma}\label{lem:dual}
    Let $J$ and $J'$ be two finite-dimensional vector spaces over $\F_q$ of the same dimension, where $q$ is a prime power. 
    Let $L\in J^*$ and $L'\in (J')^*$ be non-zero functionals. 
    Then there exists a linear isomorphism $t\colon J\to J'$ such that $L'\circ t=L$. 
\end{lemma}
\begin{proof}
    Let $U=\ker L$ and $U'=\ker L'$. Then $\dim U=\dim U'$. 
    Let $h\colon U\to U'$ be a linear isomorphism. 
    Choose $w\in J$ and $w'\in J'$ satisfying $L(w)=1=L'(w')$. 
    Note that $J=U\oplus\langle w\rangle$ and $J'=U'\oplus \langle w'\rangle$. 
    Then
    \[
    t\colon J\to J',~u+kw\mapsto h(u)+kw',\qquad u\in U,~k\in \F_q
    \]
    is a linear isomorphism, and $(L'\circ t)(u+kw)=k=L(u+kw)$.
\end{proof}

\begin{lemma}[{cf. \cite[Theorem~7.4]{T92}}]\label{lem:witt}
    Let $V$ be a hyperbolic quadratic space over $\F_q$, where $q$ is a prime power. 
    Let $U,W\leq V$. 
    If $\sigma\colon U\to W$ is an isometry, then there exists an isometry $g\colon V\to V$ such that $g|_U=\sigma$. 
\end{lemma}

\begin{lemma}[{cf. \cite[Theorem~11.59]{T92}}]\label{lem:trans}
    Let $V$ be a hyperbolic quadratic space over $\F_q$, where $q$ is a prime power. 
    Let $M_i,N_i$ $(i=1,2)$ be generators in $V$ satisfying $\dim (M_1\cap M_2)=\dim (N_1\cap N_2)$. 
    Then there exists an isometry $g\colon V\to V$ such that $g(M_i)=N_i$ $(i=1,2)$. 
    In particular, $g(M_1\cap M_2)=N_1\cap N_2$. 
\end{lemma}

\begin{lemma}\label{lem:gen}
    Let $M,N$ be generators in the dual polar graph $\D_n(q)$, where $q$ is a prime power and $n\geq 2$. Each hyperplane $T$ of $N$ lies in a unique
    other generator $N_T$, and
    \[
     \dim (M\cap N_T)=
     \begin{cases}
     \dim (M\cap N) +1,& M\cap N\leq T,\\
     \dim (M\cap N)-1,& M\cap N \nleq T.
     \end{cases}
    \]
\end{lemma}

\begin{proof}
Let $T$ be a hyperplane of $N$. The generators containing $T$
correspond to the two singular $1$-dimensional subspaces of the hyperbolic plane
$T^\perp/T$. Thus there is a unique generator $N_T$ distinct from
$N$ containing $T$, and $N\cap N_T=T$.

Let $s=\dim(M\cap T)$. Since $T$ is a hyperplane of both $N$ and
$N_T$, 
\[
\dim (M\cap N),~\dim (M\cap N_T)\in \{s,s+1\}. 
\]
In the bipartite graph $\D_n(q)$, as $N\sim N_T$, we see $d(M,N)$ and $d(M,N_T)$ have opposite parity.
Since $d(M,X)=n-\dim(M\cap X)$, we obtain $\dim(M\cap N)$ and $\dim(M\cap N_T)$ also have opposite parity, which means one is $s$ and the other is $s+1$. 
Since $\dim(M\cap N)=s$ if and only if $M\cap N\leq T$, the result follows.
\end{proof}

\begin{lemma}\label{lem:gen2}
    Let $\G=\D_{n}(q)$ be the dual polar graph where $q$ is a prime power and $n\geq 3$. 
    Let $X,R$ be generators with $d(X,R)=n$ and $W\leq X$ with $\dim W=n-2$. 
    Then there exists a unique generator $Z\in \G_2(X)\cap \G_{n-2}(R)$ containing $W$. 
\end{lemma}
\begin{proof}
    As $d(X,R)=n$, we see that $X\cap R=\{0\}$. 
    Note that
    \[
    W^\perp\cap R=W^\perp\cap R^\perp=(W+R)^\perp
    \]
    and $\dim (W^\perp \cap R)=2$. 
    Hence $W\oplus (W^\perp \cap R)$ is a generator in $\G_2(X)\cap \G_{n-2}(R)$ containing $W$. 
    
    Let $Z$ be a generator in $\G_2(X)\cap \G_{n-2}(R)$ containing $W$.  
    Then $W\leq Z\cap X$ implies $Z\cap X=W$. 
    As $Z\subseteq W^\perp$, we have $Z\cap R\subseteq W^\perp \cap R$, that is $Z\cap R=W^\perp \cap R$. 
    It follows that $Z=W\oplus (W^\perp\cap R)$. 
\end{proof}

\begin{lemma}\label{lem:ext}
Let $q$ be an even prime power, and let $B$ be an alternating bilinear
form on a finite-dimensional vector space $V$ over $\F_q$.
\begin{enumerate}
\item \label{ext:i}
There exists a quadratic form on $V$ with polar form $B$.
Moreover, any two such forms differ by $L^2$ for a unique $L\in V^*$,
where $L^2(v)=L(v)^2$.

\item \label{ext:ii}
For $U\leq V$, every quadratic form on $U$ with polar form $B|_U$
has exactly $q^{\dim V-\dim U}$ extensions to a quadratic form on $V$ with polar form $B$.

\item \label{ext:iii}
Let $U,W\leq V$, and let $Q_U$ and $Q_W$ be quadratic forms on $U$ and $W$
with polar forms $B|_U$ and $B|_W$, respectively. If $Q_U$ and $Q_W$ agree
on $U\cap W$, then they have a unique common extension to a quadratic form on $U+W$
with polar form $B|_{U+W}$.
\end{enumerate}
\end{lemma}

\begin{proof}
\begin{enumerate}
\item Let $u_1,\ldots, u_n$ be a basis of $V$. 
Then $Q$ is a quadratic form on $V$ with polar form $B$ if and only if 
\begin{equation}\label{ext}
	Q\left(\sum_{i=1}^n a_i u_i\right)=\sum_{i=1}^n c_i a_i^2+\sum_{1\leq i<j\leq n}a_ia_j B(u_i,u_j),
\end{equation}
where $c_i=Q(u_i)\in \F_q$. 

Now let $Q_1$ and $Q_2$ be quadratic forms on $V$ with polar form $B$. Since $\F_q$ has characteristic $2$, it follows from \eqref{ext} that $Q_1-Q_2=L^2$ for $L\in V^*$ if and only if
\[
	L(u_i)^2=Q_1(u_i)-Q_2(u_i), \qquad (1\leq i\leq n).
\]
Since squaring is an automorphism of $\F_q$, such an $L\in V^*$ is unique.

\item Extend a basis $u_1,\ldots, u_m$ of $U$ to a basis $u_1,\ldots, u_n$ of $V$. By \eqref{ext}, such an extension is determined by its values on $u_{m+1},\ldots, u_n$. 

\item Extend a basis of $U\cap W$ to bases of $U$ and $W$. 
Their union is a basis of $U+W$. 
Since $Q_U$ and $Q_W$ agree on $U\cap W$, they give consistent values on this basis of $U+W$.  
By \eqref{ext}, these values determine a unique quadratic form on $U+W$ with polar form $B|_{U+W}$. 
\end{enumerate}
\end{proof}

\begin{lemma}\label{lem:zero}
    Let $Q$ be a quadratic form on a finite-dimensional vector space $V$ over $\F_q$, where $q$ is a prime power. 
    If $Q$ vanishes on three distinct hyperplanes of $V$, then $Q=0$. 
\end{lemma}
\begin{proof}
    Let $H_i$ $(i=1,2,3)$ be three distinct hyperplanes on which $Q$ vanishes. 
    Choose $e_1\in H_1\setminus H_2$, $e_2\in H_2\setminus H_1$ and $e_3,\ldots, e_n$ a basis of $H_1\cap H_2$. 
    Then $e_1,\ldots, e_n$ is a basis of $V$. 
    Let $B$ be the polar form of $Q$. 
    Then $Q(e_i)=0$ $(i=1,\ldots, n)$ and $B(e_i,e_j)=0$ $(1\leq i<j\leq n,(i,j)\neq (1,2))$. 
    Note that \eqref{ext} holds for every prime power $q$, and we have
    \[
    Q\left(\sum_{i=1}^n x_ie_i\right)=x_1x_2 B(e_1,e_2). 
    \]
    Since $H_3\neq H_1,H_2$, there exists $u=\sum_{i=1}^n x_ie_i\in H_3$ with $x_1x_2\neq 0$. 
    Then $Q(u)=0$ implies $Q=0$. 
\end{proof}

\begin{lemma}\label{lem:ary} 
    Let $\G$ be a distance-regular graph with the same intersection array as the dual polar graph $\D_n(q)$, where $n\geq 3$ and $q$ is a prime power. 
    \begin{enumerate}
    \item \label{ary:i}
	Its halved graphs are distance-regular graphs with the same intersection array as the half dual polar graph $\D_{n,n}(q)$.  
    \item \label{ary:ii}
	For any vertex $r$ of $\G$, the subgraph $\Delta$ of $\G_2$ induced on $\G_n(r)$ is a distance-regular graph with the same intersection array as the alternating forms graph $\Alt_n(q)$. 
    \item \label{ary:iii}
    For any vertex $r$ of $\G$, we have $|\G_n(r)|=q^{\binom{n}{2}}$. 
    \end{enumerate}
\end{lemma}
\begin{proof}
    Since $\G$ has the same intersection array as the dual polar graph $\D_n(q)$, it is bipartite and has classical parameters. 
	A halved graph of $\G$ is also distance-regular and its intersection array is determined by that of $\G$ by \cite[Proposition~4.2.2(i)]{BCN89}. 
    Note that $\D_{n,n}(q)$ is the halved graph of $\D_n(q)$. This shows \ref{ary:i}. 
    
    By \cite[Corollary~8.4.2]{BCN89}, $\G$ is $Q$-polynomial. 
    Then \cite[Theorem~9.2]{C03} implies that $\Delta$ is distance-regular and its intersection array is determined by that of $\G$. 
    Let $\G'=\D_n(q)$ and $r'\in V(\G')$. 
    By \cite[Proposition~9.5.11(i)]{BCN89}, $\Alt_n(q)$ is isomorphic to the subgraph of $\G_2'$ induced on $\G'_n(r')$. 
    Since $\G$ and $\G'$ have the same intersection array, so do $\Delta$ and $\Alt_n(q)$. 
    This shows \ref{ary:ii}. 

    Since $\G$ has intersection numbers as in \eqref{int}, we have
    $|\G_n(r)|=\prod_{i=0}^{n-1}\frac{b_i}{c_{i+1}}=q^{\binom{n}{2}}$.
\end{proof}

\section{Construction of $\Lambda_n(q)$ and $\tD_n(q)$}\label{sec:3}
Let $q$ be a prime power and $m=n-1$ $(n\geq 2)$. 
Let $(E,Q)$ be a $2m$-dimensional hyperbolic quadratic space over $\F_q$, with dual polar graph $\C=\D_m(q)$. 
To each generator $M\in V(\C)$, we associate a set $\mL(M)$ of functions $M\to\F_q$. 
Define a graph $\G:=\G(\C,\mL)$ with vertex set
\[
V(\G) = V(\C) \cup \{(M,\ell) : M\in V(\C),~\ell\in\mL(M)\}
\]
and adjacency given by
\begin{equation}\label{adj}
\begin{aligned}
M\sim N &\iff M\sim_{\C} N,\\
(M,\ell)\sim N &\iff M=N,\\
(M,\ell)\sim (N,h) &\iff M\sim_{\C} N \text{ and } \ell|_{M\cap N}=h|_{M\cap N},
\end{aligned}
\end{equation}
for all $M,N\in V(\C)$, $\ell\in\mL(M)$, and $h\in\mL(N)$. 
We call $\C$ the \emph{core graph}. 
We call $M\in V(\C)$ a \emph{core vertex}, and $(M,\ell)\in V(\G)$ a \emph{labelled vertex}. 
We call $M$ the \emph{base} of $M$ and $(M,\ell)$, and $\ell$ the \emph{label} of $(M,\ell)$. 

The graph $\G$ is called \emph{proper} if
\begin{equation}\label{dist}
    \begin{aligned}
    d_\G(M,N)&=d_{\C}(M,N),\\
    d_\G((M,\ell),N)&=d_{\C}(M,N)+1,\\
    d_\G((M,\ell),(N,h))&=
    \begin{cases}
    d_{\C}(M,N),   & \ell|_{M\cap N}=h|_{M\cap N},\\
    d_{\C}(M,N)+2, & \ell|_{M\cap N}\neq h|_{M\cap N},
    \end{cases}
    \end{aligned}
\end{equation}
for all $M,N\in V(\C)$, $\ell\in\mL(M)$ and $h\in\mL(N)$. 
Note that the first two identities in \eqref{dist} hold for any $\mL$. 

If $\mL(M)=M^*$ for all $M\in V(\C)$, we denote the resulting graph by $\Lambda_n(q)$. 

Assume that $q$ is an even prime power. Take $(E,Q)$ as
\begin{equation}\label{EQ}
    E=\F_q^m\oplus\F_q^m,
    \qquad
    Q((\mathsf{x},\mathsf{y}))=\mathsf{y}^{\mathsf{T}}\mathsf{x},
\end{equation}
where $\mathsf{x},\mathsf{y}\in\F_q^m$ are column vectors. For $u=(\mathsf{x},\mathsf{y})$ and $v=(\mathsf{x}',\mathsf{y}')$ in $E$, define the bilinear form $\kappa$ on $E$ by
\begin{equation}\label{kap}
    \kappa(u,v)=(\mathsf{y}')^{\mathsf{T}}\mathsf{x}.
\end{equation}
Then $Q(u)=\kappa(u,u)$, and the polar form of $Q$ is
$B(u,v)=\kappa(u,v)+\kappa(v,u)$.

For each generator $M\in V(\C)$, the restriction $\kappa|_M$ is alternating because $\kappa(u,u)=Q(u)=0$. 
Write $\Q(M)$ for the set of quadratic forms on $M$ with polar form $\kappa|_M$. 
By Lemma~\ref{lem:ext}\ref{ext:i}, $\Q(M)$ is nonempty, and for any fixed $A_M\in\Q(M)$, the map
\[
M^*\longrightarrow\Q(M),\qquad \lambda\longmapsto A_M+\lambda^2
\]
is a bijection. In particular, $|\Q(M)|=q^m$.

If $\mL(M)=\Q(M)$ for all $M\in V(\C)$, we denote the resulting graph by $\tD_n(q)$. 

\subsection{Isomorphism between $\Lambda_n(q)$ and $\D_n(q)$}

\begin{theorem}\label{thm:Dn}
Let $q$ be a prime power and $n\geq 2$. Then $\Lambda_n(q)\cong \D_n(q)$. Moreover, $\Lambda_n(q)$ is proper.
\end{theorem}

\begin{proof}
Let $m=n-1$, and let $(E,Q)$ be the $2m$-dimensional hyperbolic space with dual polar graph $\C=\D_m(q)$. 
Adjoining a hyperbolic plane $\langle e,f\rangle$ orthogonally to $E$, we obtain the $2n$-dimensional hyperbolic space
$(\widehat E,\widehat Q)$ given by
\[
\widehat E=\langle e,f\rangle\mathbin{\perp}E,\qquad
\widehat Q(ae+bf+w)=ab+Q(w),
\]
where $a,b\in\F_q$ and $w\in E$. 

Since $e^\perp=\langle e\rangle\oplus E$,
we have the projection
\[
\pi\colon e^\perp\longrightarrow E,\qquad ae+w\longmapsto w.
\]
For each generator $X$ of $\widehat E$, let
\[
Y_X=X\cap e^\perp,\qquad M_X=\pi(Y_X).
\]
Since $\widehat Q(ae+w)=Q(w)$, the space $M_X$ is totally singular. 
As $e\in e^\perp$, we have $\ker(\pi|_{Y_X})=Y_X\cap\langle e\rangle=X\cap \langle e\rangle$. 
If $e\in X$, then $X=X^\perp\leq e^\perp$, which implies $Y_X=X$.
Since $\ker(\pi|_{Y_X})=\langle e\rangle$, we have $\dim M_X=m$, and $X=\langle e\rangle\oplus M_X$.
If $e\notin X$, then $X=X^\perp \nleq e^\perp$, which implies $\dim Y_X=m$. 
Since $\ker(\pi|_{Y_X})=\{0\}$, we have $\dim M_X=m$,
and there is a unique $\lambda_X\in M_X^*$ such that
\[
Y_X=\{u+\lambda_X(u)e : u\in M_X\}.
\]
In both cases, $M_X$ is a generator of $E$. 

Define
$\varphi\colon V(\D_n(q))\to V(\Lambda_n(q))$ by
\[
\varphi(X)=
\begin{cases}
M_X, & e\in X,\\
(M_X,\lambda_X), & e\notin X.
\end{cases}
\]
Fix $M\in V(\C)$ and $\lambda\in M^*$. 
Let 
\[
C_M:=\langle e\rangle\oplus M,\qquad Y(M,\lambda):=\{u+\lambda(u)e : u\in M\}. 
\]
The unique preimage of $M$ is the generator $C_M$. 
By Lemma~\ref{lem:gen}, the hyperplane $Y(M,\lambda)$ of $C_M$ lies in a unique other generator,
denoted by $X(M,\lambda)$. 
Since $Y(M,\lambda)+\langle e\rangle=C_M$, we have $e\notin X(M,\lambda)$, which implies $\dim (X(M,\lambda)\cap e^\perp) =m$. 
Since $Y(M,\lambda)\leq  X(M,\lambda)\cap e^\perp$, we have $X(M,\lambda)\cap e^\perp=Y(M,\lambda)$. 
It follows that $\varphi(X(M,\lambda))=(M,\lambda)$. 
Any preimage of $(M,\lambda)$ must contain $Y(M,\lambda)$ and differ from $C_M$, so this preimage is unique. This shows $\varphi$ is a bijection with 
\[
\varphi (C_M)=M,\qquad \varphi (X(M,\lambda))=(M,\lambda).
\]

Let $M,N\in V(\C)$, $\lambda\in M^*$ and $\mu\in N^*$. 
Let $J=M\cap N$ and $j=\dim J$. 
Since $C_N\leq e^\perp$ and $X(M,\lambda)\cap e^\perp=Y(M,\lambda)$,
we have
\[
    C_M\cap C_N=\langle e\rangle\oplus J,\qquad
    X(M,\lambda)\cap C_N=\{u+\lambda(u)e:u\in J\},
\]
with dimensions $j+1$ and $j$, respectively. 
Note that $X(M,\lambda)\cap C_N\leq Y(N,\mu)$ if and only if $\lambda|_J=\mu|_J$. 
Applying Lemma~\ref{lem:gen} to $X(M,\lambda)$ and the hyperplane $Y(N,\mu)$ of $C_N$, we have
\[
    \dim\bigl(X(M,\lambda)\cap X(N,\mu)\bigr)=
    \begin{cases}
    j+1, & \lambda|_J=\mu|_J,\\
    j-1, & \lambda|_J\neq \mu|_J.
    \end{cases}
\]
Using $d_{\C}(M,N)=n-1-j$ and $d_{\D_n(q)}(X,X')=n-\dim (X\cap X')$, we have 
\begin{equation}\label{Dn}
    \begin{aligned}
    d_{\D_n(q)}(C_M,C_N)&=d_{\C}(M,N),\\
    d_{\D_n(q)}(X(M,\lambda),C_N)&=d_{\C}(M,N)+1,\\
    d_{\D_n(q)}(X(M,\lambda),X(N,\mu))
    &=
    \begin{cases}
    d_{\C}(M,N),&\lambda|_J=\mu|_J,\\
    d_{\C}(M,N)+2,&\lambda|_J\neq \mu|_J.
    \end{cases}
    \end{aligned}
\end{equation}
By \eqref{Dn} and \eqref{adj}, two vertices of $\D_n(q)$ are adjacent if and only if their images under $\varphi$ are adjacent. 
Thus $\varphi$ is a graph isomorphism. 
Since $\varphi$ preserves distances, \eqref{Dn} implies \eqref{dist} for $\Lambda_n(q)$, that is $\Lambda_n(q)$ is proper.
\end{proof}

\subsection{Intersection numbers of $\tD_n(q)$}

\begin{lemma}\label{lem:psi}
Let $q$ be an even prime power and $n\geq 2$.
Let $x,y\in V(\tD_n(q))$ with bases $M,N$, respectively. 
Let $A_M\in\Q(M)$ and $A_N\in\Q(N)$ satisfy  $A_N|_{M\cap N}=A_M|_{M\cap N}$. 
There exist forms $A_P\in\Q(P)$, one for each remaining generator $P$, such that
\begin{equation}\label{psi:a}
    A_P|_{M\cap P}=A_M|_{M\cap P}
    \quad\text{and}\quad
    A_P|_{N\cap P}=A_N|_{N\cap P}.    
\end{equation}
For any such choice, $\Q(P)=\{A_P+\lambda^2:\lambda\in P^*\}$ for all generators $P$, and the map $\psi\colon V(\tD_n(q))\to V(\Lambda_n(q))$ given by
\begin{equation}\label{psi:b}
    \psi(P)=P,\qquad
    \psi((P,A_P+\lambda^2))=(P,\lambda)
\end{equation}
is a bijection. 
Moreover, for $U\in\{M,N\}$ and all generators $P$, 
\begin{equation}\label{psi:c}
    (A_U+\mu^2)|_{U\cap P}=(A_P+\lambda^2)|_{U\cap P}
    \iff \mu|_{U\cap P}=\lambda|_{U\cap P}
    \qquad (\mu\in U^*,\ \lambda\in P^*).
\end{equation}
\end{lemma}

\begin{proof}
    For each remaining generator $P$, note that the restrictions $A_M|_{M\cap P}$ and $A_N|_{N\cap P}$ agree on
    $M\cap N\cap P$. Lemma~\ref{lem:ext}\ref{ext:iii} implies that they have a common
    extension to $(M\cap P)+(N\cap P)$, which extends to a form $A_P\in \Q(P)$ by Lemma~\ref{lem:ext}\ref{ext:ii}. 
    This shows \eqref{psi:a}. 
    By Lemma~\ref{lem:ext}\ref{ext:i}, $\Q(P)=\{A_P+\lambda^2 : \lambda\in P^*\}$ for all generators $P$. 
    Then $\psi\colon V(\tD_n(q))\to V(\Lambda_n(q))$ is a bijection. 
    Since squaring is bijective on $\F_q$, we have \eqref{psi:c} by \eqref{psi:a}. 
\end{proof}

\begin{theorem}\label{thm:tDn}
Let $q$ be an even prime power and $n\geq 2$. 
Then $\tD_n(q)$ is a bipartite distance-regular graph with diameter $n$ and intersection numbers
\[
c_i=[i]_q,\qquad a_i=0,\qquad b_i=[n]_q-[i]_q=q^i[n-i]_q
\qquad (0\leq i\leq n).
\]
Moreover, $\tD_n(q)$ is proper. 
\end{theorem}

\begin{proof}
Let $\G=\tD_n(q)$ and $\Delta=\Lambda_n(q)$. 

Fix $x,y\in V(\G)$ with bases $M,N$, respectively. 
Choose $A_M\in\Q(M)$. 
By Lemma~\ref{lem:ext}\ref{ext:ii}, there exists $A_N\in\Q(N)$ such that $A_N|_{M\cap N}=A_M|_{M\cap N}$. 
By Lemma~\ref{lem:psi}, we can choose $A_P\in \Q(P)$, one for each remaining generator, satisfying \eqref{psi:a}, and the map $\psi\colon V(\G)\to V(\Delta)$ defined by \eqref{psi:b} is a bijection. 

For $u,v\in V(\G)$, define $\rho(u,v)$ by the right-hand side of
\eqref{dist}. 
By Theorem~\ref{thm:Dn}, $\Delta$ is proper. 
By \eqref{psi:b} and \eqref{psi:c}, we have 
\begin{equation}\label{tDn:3}
\rho(x,z)=d_\Delta(\psi(x),\psi(z)),\qquad 
\rho(y,z)=d_\Delta(\psi(y),\psi(z))\qquad z\in V(\G). 
\end{equation}
Let $i=\rho(x,y)=d_\Delta (\psi(x),\psi(y))$ and $R_j(z)=\{w\in V(\G):\rho(z,w)=j\}$. 
Note that $R_1(y)=\G(y)$ and $R_0(x)=\{x\}$. 
Then \eqref{tDn:3} implies
\begin{equation}\label{tDn:4}
    \psi(\G(y))=\Delta(\psi(y)),\qquad \psi(R_j(x))=\Delta_j(\psi(x))\qquad (0\leq j\leq n).     
\end{equation}
Since $\Delta\cong \D_n(q)$, $\psi(y)$ has $[n]_q$ neighbors, among which $[i]_q$ are in $\Delta_{i-1}(\psi(x))$, and $[n]_q-[i]_q$ are in $\Delta_{i+1}(\psi(x))$. 
By \eqref{tDn:4}, we have
\begin{equation}\label{tDn:5}
    |\G(y)|=[n]_q, \qquad
    |\G(y)\cap R_{i-1}(x)|=[i]_q,\qquad  |\G(y)\cap R_{i+1}(x)|=[n]_q-[i]_q.
\end{equation}

Note that \eqref{tDn:5} holds for arbitrary $x,y$ with $y\in R_i(x)$, and $\rho(x,\cdot)$ changes by $1$ along an edge. 
As $\rho(x,\cdot)$ changes from $i$ to $0$ along a $yx$-path, we see that $d_\G(x,y)\geq \rho(x,y)$. 
Conversely, set $y=y_i$. 
For $j=i,i-1,\ldots, 1$, choose $y_{j-1}\in \G(y_j)\cap R_{j-1}(x)$. 
Then we obtain a $yx$-path of length $i$, that is $d_\G(x,y)\leq \rho(x,y)$. 
Hence $\rho=d_\G$ and $\G$ is proper. 
Moreover, $R_i(u)=\G_i(u)$ and $\G$ is bipartite distance-regular with diameter $n$ and the same intersection numbers as $\D_n(q)$. 
\end{proof}

\begin{remark*}
    \begin{enumerate}
        \item If $n=2$, then $\tD_2(q)$ has intersection array $\{q+1,q\,;\,1,q+1\}$, that is $\tD_2(q)\cong K_{q+1,q+1}$. Henceforth we assume $n\geq 3$. 
        \item If $n=3$, then the halved graphs are complete. 
        Therefore we assume $n\geq 4$ when considering halved graphs. 
    \end{enumerate}   
\end{remark*}

\section{Local structure of $\tD_n(q)$}\label{sec:4}

\begin{lemma}\label{lem:cor}
Let $q$ be an even prime power and $n\geq 3$. 
Let $\G=\tD_n(q)$, $x$ a core vertex, and $r\in\G_n(x)$ a labelled vertex.
\begin{enumerate}
    \item \label{cor:i}
    For any three distinct vertices $y_1,y_2,y_3\in \G(x)$,
    \[
        |\G(y_1)\cap\G(y_2)\cap\G(y_3)|\in\{1,q+1\}.
    \]
    \item \label{cor:ii}
    If $n\geq 4$, then for any three maximal cliques $C_1,C_2,C_3$ in the local graph of $\G_2$ at $x$, 
    \[
        q\mid |C_1\cap C_2\cap C_3|.
    \]
    \item\label{cor:iii}
    If $n\geq 4$, then for any two distinct maximal cliques $C_1',C_2'$ in the subgraph of $\G_2$ induced on $\G_2(x)\cap\G_n(r)$, 
    \[
    |C_1'\cap C_2'|\in\{0,q-1,q^2-1\}. 
    \]
\end{enumerate}
\end{lemma}

\begin{proof}
Let $\Lambda=\Lambda_n(q)$. 
Theorem~\ref{thm:Dn} and Theorem~\ref{thm:tDn} imply that both $\G$ and $\Lambda$ are proper. 

Let $x=M$ and $r=(N,g)$. 
As $d_{\G}(x,r)=n$, \eqref{dist} implies $M\cap N=\{0\}$. 
Fix $A_M\in \Q(M)$ and let $A_N=g$. 
By Lemma~\ref{lem:psi}, we can choose $A_P\in \Q(P)$, one for each remaining generator, satisfying \eqref{psi:a}, and the map $\psi\colon V(\G)\to V(\Lambda)$ defined by \eqref{psi:b} is a bijection. 
    
If $P$ and $R$ are distinct neighbors of $M$ in $\C$, then
$P\cap M$ and $R\cap M$ are distinct hyperplanes of $M$, since each
hyperplane of $M$ lies in a unique other generator (Lemma~\ref{lem:gen}). 
Hence
\[
P\cap R\ \leq\ \bigl((P\cap M)+(R\cap M)\bigr)^\perp
=M^\perp=M.
\]
By \eqref{psi:a}, we obtain $A_P|_{P\cap R}=A_M|_{P\cap R}=A_R|_{P\cap R}$.  
Hence for $P,R\in \{M\}\cup \C(M)$, we see that 
\begin{equation}\label{cor:2}
    (A_P+\lambda^2)|_{P\cap R}=(A_R+\mu^2)|_{P\cap R}
    \iff \lambda|_{P\cap R}=\mu|_{P\cap R}
    \qquad (\lambda\in P^*, \mu\in R^*).
\end{equation}

Let $S=\{x\}\cup \G(x)\cup\G_2(x)$. Since $\G$ is proper, \eqref{dist} implies 
\[
S=\{(P,\ell):d_{\C}(M,P)\leq 1,~\ell\in \Q(P)\}\cup\{P:d_{\C}(M,P)\leq 2\}. 
\]
As $\Lambda$ is also proper (Theorem~\ref{thm:Dn}), \eqref{dist}, \eqref{psi:c} and \eqref{cor:2} imply that 
for $w,w'\in S$, 
\[
d_\G(x,w)=d_\Lambda(\psi(x),\psi(w)),\quad d_\G(r,w)=d_\Lambda(\psi(r),\psi(w)),\quad d_\G(w,w')=d_\Lambda(\psi(w),\psi(w')).
\]
As $\Lambda \cong \D_n(q)$ (Theorem~\ref{thm:Dn}), it suffices to prove the corresponding statements for vertices $X,R$ of $\Delta=\D_n(q)$ with $d_\Delta(X,R)=n$. 

For $W\leq X$, define $W^\circ=\{\lambda\in X^* : \lambda|_W=0\}$. 
Consider the projective space $\PG(X^*)$. 
For $Y\in \Delta(X)$, let $p_Y=(Y\cap X)^\circ$, which is a projective point. 
Note that each hyperplane of $X$ lies in a unique vertex of $\Delta(X)$ (Lemma~\ref{lem:gen}). 
Then $Y\mapsto p_Y$ is a bijection from $\Delta(X)$ to the projective points of $\PG(X^*)$. 

For $Z\in \Delta_2(X)$, let $L_Z=(Z\cap X)^\circ$, which is a projective line.  
For $Y\in \Delta(X)$, by Lemma~\ref{lem:gen},
\[
Y\in \Delta(Z)\iff Z\cap X\subseteq Y\cap X\iff p_Y\in L_Z.
\]
Take a projective line $L$ and two distinct projective points $p_{Y_1},p_{Y_2}\in L$. 
Note that $\Delta$ is bipartite and $c_2=q+1$. 
The vertices $Z\in \Delta_2(X)$ with $L_Z=L$ are exactly the $q$ common neighbors of $Y_1$ and $Y_2$ in $\Delta_2(X)$. 
It follows that each projective line $L$ in $\PG(X^*)$ corresponds to $q$ distinct vertices in $\Delta_2(X)$. 

Let $Y_1,Y_2,Y_3\in\Delta(X)$ be distinct. 
As $\Delta$ is bipartite, their common neighbors are $X$ and those $Z\in\Delta_2(X)$ for which $L_Z$ contains $p_{Y_1},p_{Y_2},p_{Y_3}$. 
Thus their common neighbors consist of $X$ together with $q$ vertices in $\Delta_2(X)$ if the three points are collinear, and only $X$ otherwise. 
This shows \ref{cor:i}. 

Let $Z_1,Z_2\in \Delta_2(X)$ be distinct. 
As $\Delta$ is bipartite, we have $d_\Delta(Z_1,Z_2)\in\{2,4\}$. 
If $L_{Z_1}$ and $L_{Z_2}$ have a projective point in common, then $d_\Delta(Z_1,Z_2)=2$.
Suppose $L_{Z_1}$ and $L_{Z_2}$ have no projective point in common. 
Note that $L_{Z_i}=S_i^\circ$, where $S_i=Z_i\cap X$. 
Then $(S_1+S_2)^\circ=S_1^\circ\cap S_2^\circ=\{0\}$, so $S_1+S_2=X$.
It follows that
\[
    Z_1\cap Z_2\leq (S_1+S_2)^\perp=X^\perp=X.
\]
Thus $Z_1\cap Z_2=S_1\cap S_2$, whose dimension is $2(n-2)-n=n-4$. 
Hence $d_\Delta(Z_1,Z_2)=4$. 
It follows that $d_{\Delta}(Z_1,Z_2)=2$ if and only if $L_{Z_1}$ and $L_{Z_2}$ have a projective point in common. 
In the graph $\Delta_2$, any maximal clique in $\Delta_2(X)$ containing $Z$ must contain the $q$ vertices corresponding to $L_Z$. 
This shows \ref{cor:ii}. 

By Lemma~\ref{lem:gen2}, each projective line $L$ in $\PG(X^*)$ corresponds to exactly $q-1$ vertices in $\Delta_2(X)\cap \Delta_n(R)$. 
Then any maximal clique in the subgraph of $\Delta_2$ induced on $\Delta_2(X)\cap\Delta_n(R)$ corresponds to either all projective lines containing a fixed projective point or all projective lines contained in a fixed projective plane (see \cite[p.~268]{BCN89}).  
Moreover, the intersection of any two distinct maximal cliques corresponds to $0$, $1$ or $q+1$ projective lines. 
This shows \ref{cor:iii}. 
\end{proof}

\begin{lemma}\label{lem:lab}
Let $q$ be an even prime power and $n\geq 3$. 
Let $\G=\tD_n(q)$. 
There exist labelled vertices $x$ and $r\in \G_n(x)$ with the following properties.
\begin{enumerate}
    \item\label{lab:i}
    There are three distinct vertices $y_1,y_2,y_3\in\G(x)$ such that
    \[
        |\G(y_1)\cap\G(y_2)\cap\G(y_3)|=2.
    \]
    \item\label{lab:ii}
    If $n\geq 4$, then there are three distinct maximal cliques
    $C_1,C_2,C_3$ in the local graph of $\G_2$ at $x$ such that
    \[
        |C_1\cap C_2\cap C_3|=1.
    \]
    \item\label{lab:iii}
    If $n\geq 4$, then there are two distinct maximal cliques $C_1',C_2'$ in the subgraph of $\G_2$ induced on $\G_2(x)\cap\G_n(r)$ such that
    \[
    |C_1'\cap C_2'|=q. 
    \]
\end{enumerate}
\end{lemma}

\begin{proof}
    Let $m=n-1$. Write $E=V\oplus V^*$, where $V=\F_q^m$.
    With respect to the standard basis $e_1,\ldots,e_m$ of $V$ and its dual
    basis $e_1^*,\ldots,e_m^*$ of $V^*$, \eqref{EQ} and \eqref{kap} give
    \[
        Q((u,\alpha))=\alpha(u),\qquad
        \kappa((u,\alpha),(v,\beta))=\beta(u)
    \]
    for all $u,v\in V$ and $\alpha,\beta\in V^*$. 
    
    For $U\leq V$, let $U^\circ=\{\lambda \in V^*:\lambda|_U=0\}$ and $M_U=U\oplus U^\circ$. 
    Note that $M_U$ is a generator on which $\kappa$ vanishes. 
    For any generator $R$ on which $\kappa$ vanishes, consider the projection $\pi\colon V\oplus V^*\to V$, $(u,\alpha)\mapsto u$. 
    We obtain $R\leq M_U$, where $U=\pi(R)$. 
    Since generators have the same dimension, we have $R=M_U$. 
    For $U,W\leq V$, using $U^\circ\cap W^\circ=(U+W)^\circ$, we have
    \begin{equation}\label{lab:1}
        M_U\cap M_W=(U\cap W)\oplus (U+W)^\circ. 
    \end{equation}
    It follows that 
    \[
    m-\dim(M_U\cap M_W)=(\dim U-\dim (U\cap W))+(\dim W-\dim (U\cap W)). 
    \]
    By \eqref{adj}, two labelled vertices $(M_U,0)$ and $(M_W,0)$ are adjacent exactly when one of $U,W$ is a hyperplane of the other. 

    Choose a $2$-dimensional subspace $L\leq V$ and three distinct $1$-dimensional subspaces $p_1,p_2,p_3\leq L$. 
    Consider the labelled vertices 
    \[
    x=(M_{\{0\}},0),\qquad x'=(M_L,0),\qquad y_i=(M_{p_i},0),\qquad i=1,2,3. 
    \]
    Since the bases $M_{p_i}$ $(1\leq i\leq 3)$ are distinct, by \eqref{adj}, any common neighbor of $y_1,y_2,y_3$ is a labelled vertex $(R,h)$ with $h|_{M_{p_i}\cap R}=0$. 
    By Lemma~\ref{lem:gen}, $M_{p_i}\cap R$ $(i=1,2,3)$ are distinct hyperplanes of $R$. 
    Then Lemma~\ref{lem:zero} implies that $h=0$. 
    It follows that $\kappa|_R=0$ and $R=M_U$, with $U=\{0\}$ or $L$. 
    Hence 
    \begin{equation}\label{lab:2}
        \G(y_1)\cap\G(y_2)\cap\G(y_3)=\{x,x'\}.
    \end{equation}
    This shows \ref{lab:i}. 

    Let 
    \[
    C_i=\G(y_i)\setminus \{x\}\quad(1\leq i\leq 3).
    \]
    Note that $\G$ is bipartite with valency $k=[n]_q$, $c_j=[j]_q$ and $b_j=q^j[n-j]_q$ (Theorem~\ref{thm:tDn}). 
    Each $C_i$ is a clique in the local graph of $\G_2$ at $x$, with $|C_i|=k-1$. 
    For $z\in \G_2(x)\setminus C_i$, we have $d_{\G}(y_i,z)=3$. 
    Then $|\G(y_i)\cap \G_2(z)|=c_3$. 
    It follows that in the graph $\G_2$, $z$ is adjacent to $c_3-1$ vertices of $C_i$. 
    If $n\geq 4$, we see that $c_3-1<|C_i|$ and each $C_i$ is maximal. 
    By \eqref{adj}, $M_{p_i}$ is the unique core vertex in $C_i$, which implies that $C_1,C_2,C_3$ are distinct. 
    Then \eqref{lab:2} implies that $C_1\cap C_2\cap C_3=\{x'\}$. 
    This shows \ref{lab:ii}. 

    Let $p_i=\langle e_i\rangle$ $(i=1,2)$, and extend $e_1,e_2$ to a basis $e_1,\ldots,e_m$ of $V$ with dual basis $e_1^*,\ldots, e_m^*$ of $V^*$. 
    Let $\lambda_0=e_1^*+e_2^*$. 
    Note that $t\mapsto t^2+t$ is an endomorphism of $(\F_q,+)$ with kernel $\{0,1\}$, so its image has size $\frac{q}{2}$. 
    Choose $0\neq b\in\F_q$ outside this image.
    Then the polynomial $T^2+T+b$ has no roots in $\F_q$. 
    Note that $\kappa$ vanishes on $M_{\ker \lambda_0}$. 
    Take $r=(M_{\ker\lambda_0},g)$, where
    \[
        g((u,c\lambda_0))=e_1^*(u)^2+b c^2,\qquad (u,c\lambda_0)\in \ker \lambda_0\oplus \langle \lambda_0\rangle =M_{\ker \lambda_0},
    \]
    is a quadratic form on $M_{\ker \lambda_0}$ with zero polar form, that is $g\in \Q(M_{\ker \lambda_0})$. 

    \noindent\textbf{Claim.} 
    $r\in \G_n(x)$ and $\G(y_1)\cap\G(y_2)\subseteq\G_n(r)$. 

    \begin{proof}[Proof of Claim]
    Since $M_{p_1}\ne M_{p_2}$, by \eqref{adj}, every vertex in $\G(y_1)\cap\G(y_2)$ is a labelled vertex $(R,h)$ with 
    $M_{p_i}\cap R$ a hyperplane in $R$ and $h|_{M_{p_i}\cap R}=0$ $(i=1,2)$. 
    Since $\lambda_0(e_i)\neq 0$, we have $M_{p_i}\cap M_{\ker \lambda_0}=\{0\}$ by \eqref{lab:1}. 
    Then Lemma~\ref{lem:gen} implies $\dim (M_{\ker \lambda_0}\cap R)=\dim (M_{\ker \lambda_0}\cap M_{p_i})+1=1$. 
    Take $0\neq v\in M_{\ker \lambda_0}\cap R$. 
    Note that $(M_{p_1}\cap R)+(M_{p_2}\cap R)=R$, as $M_{p_i}\cap R$ $(i=1,2)$ are distinct hyperplanes in $R$ (Lemma~\ref{lem:gen}). 
    Thus we can write
    \[
    v=v_1+v_2,\qquad v_i=(a_ie_i,f_i)\in M_{p_i}\cap R,
    \]
    where $(a_ie_i,f_i)\in V\oplus V^*$ and $f_i(e_i)=0$. 
    Then $v\in M_{\ker \lambda_0}$ implies $a_1=a_2=a$ and $f_1+f_2=c\lambda_0$ for some $a,c\in \F_q$. 
    Then 
    \[
    h(v)=h(v_1)+h(v_2)+\kappa(v_1,v_2)=f_2(a_1e_1)=ac,\qquad g(v)=a^2+b c^2.
    \]
    Since $(a,c)\neq (0,0)$ and $T^2+T+b$ has no roots in $\F_q$, we have $h(v)\neq g(v)$. 
    As $\G$ is proper (Theorem~\ref{thm:tDn}), by \eqref{dist}, we have $\G(y_1)\cap\G(y_2)\subseteq\G_n(r)$. 
    Then $x\in \G(y_1)\cap\G(y_2)$ implies $r\in \G_n(x)$.     
    \end{proof}

    Let $C_i'=C_i\cap \G_n(r)$ $(i=1,2)$. 
    By the Claim,
    \[
        C_1'\cap C_2'=(\G(y_1)\cap\G(y_2))\setminus\{x\},
        \qquad |C_1'\cap C_2'|=c_2-1=q.
    \]
    Since $M_{p_i}\cap M_{\ker \lambda_0}=\{0\}$, by \eqref{dist}, we have $d_\G(r,y_i)=n-1$. 
    Then $|C_i'|=b_{n-1}-1=q^{n-1}-1$. 
    In the subgraph of $\G_2$ induced on $\G_2(x)\cap\G_n(r)$, any vertex outside $C_i'$ is adjacent to at most
    $c_3-1=q^2+q$ vertices of $C_i'$. 
    If $n\geq 4$, we see that $q^2+q<q^{n-1}-1$ and both cliques are maximal. 
    As $|C_1'|\neq |C_1'\cap C_2'|$, the two cliques are distinct. 
    This shows \ref{lab:iii}. 
\end{proof}

\section{Vertex orbits}\label{sec:5}

\begin{lemma}\label{lem:aut}
Let $q$ be an even prime power and $n\geq3$. 
Let $\G=\tD_n(q)$ with labelled vertices $(M_i,\ell_i)$ and $(N_i,h_i)$ satisfying 
\begin{equation}\label{aut:a}
    d_\G(M_1,M_2)=d_\G(N_1,N_2),\qquad
    d_\G((M_1,\ell_1),(M_2,\ell_2))=d_\G((N_1,h_1),(N_2,h_2)).
\end{equation}
Then there is an automorphism $\varphi$ of $\G$ such that
\begin{equation}\label{aut:b}
    \varphi(M_i)=N_i,\qquad \varphi((M_i,\ell_i))=(N_i,h_i),\qquad i=1,2. 
\end{equation}
\end{lemma}

\begin{proof}
Let $(E,Q)$ be the hyperbolic quadratic space associated with $\G$. 
Let $J=M_1\cap M_2$ and $J'=N_1\cap N_2$. By \eqref{aut:a} and \eqref{dist},
we have $\dim J=\dim J'$, and $\ell_1|_J=\ell_2|_J$ if and only if $h_1|_{J'}=h_2|_{J'}$.
Note that $\ell_1|_J$ and $\ell_2|_J$ share the polar form $\kappa|_J$, while $h_1|_{J'}$ and $h_2|_{J'}$ share the polar form $\kappa|_{J'}$.
By Lemma~\ref{lem:ext}\ref{ext:i}, there exist
$L\in J^*$ and $L'\in (J')^*$ such that
\begin{equation}\label{aut:1}
    \ell_1|_J+\ell_2|_J=L^2,\qquad
    h_1|_{J'}+h_2|_{J'}=(L')^2.
\end{equation}
Since $L$ and $L'$ are either both zero or both nonzero, 
by Lemma~\ref{lem:dual} 
there is an isomorphism $t\colon J\to J'$ such that 
\begin{equation}\label{aut:2}
    L'\circ t=L.
\end{equation}

By Lemma~\ref{lem:trans}, there exists an isometry $g_1\colon E\to E$ such that $g_1(M_i)=N_i$ $(i=1,2)$. 
Choose $V_i\leq M_i$ such that $M_i=J\oplus V_i$.  
Then $M_1+M_2=J\oplus V_1\oplus V_2$ and $N_i=J'\oplus g_1(V_i)$.  
Since $J$ and $J'$ are totally singular and orthogonal to $M_1+M_2$ and $N_1+N_2$, respectively, the map
\[
g_2:M_1+M_2\to N_1+N_2,~u+v_1+v_2\mapsto t(u)+g_1(v_1)+g_1(v_2),\qquad u\in J,~v_i\in V_i
\]
is an isometry with $g_2(M_i)=N_i$ $(i=1,2)$. 
By Lemma~\ref{lem:witt}, $g_2$ extends to an isometry $g\colon E\to E$. 
Then $g$ satisfies
\begin{equation}\label{aut:7}
    g|_J=t,\quad gM_i=N_i,\qquad i=1,2. 
\end{equation}

Define a bilinear form $A_g$ on $E$ by
\begin{equation}\label{aut:3}
    A_g(u,v)=\kappa(u,v)+\kappa(gu,gv),\qquad u,v\in E. 
\end{equation}
And $A_g(u,u)=Q(gu)+Q(u)=0$ implies that $A_g$ is alternating. 
Define a quadratic form $F_i$ on $M_i$ $(i=1,2)$ by
\begin{equation}\label{aut:8}
    F_i(u)=\ell_i(u)+h_i(gu),\qquad u\in M_i. 
\end{equation}
The polar form of $F_i$ is $A_g|_{M_i}$. By \eqref{aut:1}, \eqref{aut:2} and \eqref{aut:7} 
\[
    F_1(u)+F_2(u)=L(u)^2+L'(tu)^2=0,\qquad u\in J, 
\]
that is $F_1$ and $F_2$ agree on $J$. 
By Lemma~\ref{lem:ext}\ref{ext:iii} and~\ref{ext:ii}, $F_1$ and $F_2$ have a common extension to a quadratic form $F$ on $E$ with polar form $A_g$.

For each generator $P$ and each $s\in\Q(P)$, define the quadratic form $s'$ on $gP$ by
\begin{equation}\label{aut:4}
    s'(gu)=s(u)+F(u)\qquad u\in P.
\end{equation}
As the polar forms of $s$ and $F|_P$ are $\kappa|_P$ and $A_g|_P$, respectively, by \eqref{aut:3} the polar form of $s'$ at $gu,gv$ is
$\kappa(u,v)+A_g(u,v)=\kappa(gu,gv)$. 
Hence $s'\in\Q(gP)$ and the map $s\mapsto s'$ is a bijection from $\Q(P)$ to $\Q(gP)$. 

Consider generators $P_i$ and $s_i\in \Q(P_i)$ $(i=1,2)$. 
As $g$ is an isometry, we have
\begin{equation}\label{aut:5}
    \dim (P_1\cap P_2)=\dim (gP_1\cap gP_2).
\end{equation}
By \eqref{aut:4}, we obtain
\begin{equation}\label{aut:6}
    s_1|_{P_1\cap P_2}=s_2|_{P_1\cap P_2}\iff s_1'|_{gP_1\cap gP_2}=s_2'|_{gP_1\cap gP_2}.
\end{equation}

Define $\varphi\colon V(\G)\to V(\G)$ by
\[
    \varphi(P)=gP,\qquad \varphi((P,s))=(gP,s').
\]
Then \eqref{aut:5}, \eqref{aut:6} and \eqref{adj} show that $\varphi$ is an automorphism of $\G$. 
Moreover, $gM_i=N_i$ by \eqref{aut:7}, and
\[
\ell_i'(gu)=\ell_i(u)+F(u)=h_i(gu) \qquad u\in M_i
\]
by \eqref{aut:4} and \eqref{aut:8}, that is $\ell_i'=h_i$. 
This shows \eqref{aut:b}. 
\end{proof}

\begin{theorem}\label{thm:orb}
Let $q$ be an even prime power and $n\geq 3$. 
Let $\G=\tD_n(q)$. 
\begin{enumerate}
    \item \label{orb:i}
    The core vertices and the labelled vertices are the two vertex orbits of
    $\tD_n(q)$, of sizes
    \[
    \prod_{i=0}^{n-2}(q^i+1),\qquad q^{n-1}\prod_{i=0}^{n-2}(q^i+1),
    \]
    respectively. 
    \item \label{orb:ii}
    The two halved graphs of $\G$ are isomorphic. 
    Denote either of them by $\tD_{n,n}(q)$. 
    \item \label{orb:iii}
    If $n\geq 4$, the core vertices and the labelled vertices are the two vertex orbits of
    $\tD_{n,n}(q)$, of sizes
    \[
    \prod_{i=1}^{n-2}(q^i+1),\qquad q^{n-1}\prod_{i=1}^{n-2}(q^i+1),
    \]
    respectively. 
    \item \label{orb:iv}
    For all labelled vertices $r\in V(\G)$, the subgraphs of $\G_2$ induced on $\G_n(r)$ are isomorphic. 
    Denote any one of them by $\tAlt_n(q)$. 
    \item \label{orb:v}
    If $n\geq 4$, the core vertices and the labelled vertices are the two vertex orbits of $\tAlt_n(q)$, of sizes
    \[
    q^{\binom{n-1}{2}}, \qquad 
    (q^{n-1}-1) q^{\binom{n-1}{2}},
    \]
    respectively. 
\end{enumerate}
\end{theorem}

\begin{proof}
	Let $m=n-1$. 
	By Theorem~\ref{thm:tDn}, $\G$ is bipartite and proper. 
	Note that the two parts of the bipartition of $V(\G)$ are blocks of imprimitivity for $\Aut(\G)$.  
\begin{enumerate}
    \item Let $(M,\ell)$ and $(N,h)$ be labelled vertices. 
	Applying Lemma~\ref{lem:aut} to the ordered pairs $((M,\ell),(M,\ell))$ and $((N,h),(N,h))$, 
    we obtain an automorphism of $\G$ sending $M$ to $N$ and $(M,\ell)$ to $(N,h)$. 
	Thus vertices of the same type are in the same orbit.
	By Lemma~\ref{lem:cor}\ref{cor:i} and Lemma~\ref{lem:lab}\ref{lab:i}, these are exactly the two orbits. 
	The number of core vertices follows from \cite[Lemma~9.4.1]{BCN89}. 
	As $|\Q(M)|=q^m$ (Lemma~\ref{lem:ext}\ref{ext:i}), we have the number of labelled vertices.
	This shows \ref{orb:i}. 
    
    \item Choose adjacent core vertices $M,N$. 
    By \ref{orb:i}, there exists an automorphism $g'$ of $\G$ sending $M$ to $N$, which induces an isomorphism between the two halved graphs. 
	This shows \ref{orb:ii}. 
    
    \item Assume $n\geq4$. Let $H$ be either halved graph. 
    For any two vertices of the same type in $H$, \ref{orb:i} gives an automorphism of $\G$ sending one to the other, which induces an automorphism of $H$. 
    Hence vertices of the same type in $H$ are in the same orbit of $H$. 
	By Lemma~\ref{lem:cor}\ref{cor:ii} and Lemma~\ref{lem:lab}\ref{lab:ii}, these are exactly the two orbits. 
    Note that $g'$ in the proof of \ref{orb:ii} preserves vertex types and interchanges the two halved graphs, mapping each orbit of one onto the corresponding orbit of the other.
    It follows that the number of vertices of each type in $H$ is half of that in $\G$. 
    This shows \ref{orb:iii}. 
    
    \item For each labelled vertex $r$, let $\Delta^r$ be the subgraph of $\G_2$ induced on $\G_n(r)$.
    Given two labelled vertices $r$ and $r'$, \ref{orb:i} gives an automorphism $g$ of $\G$ sending $r$ to $r'$. 
    As $g$ induces an automorphism of $\G_2$ and $g(\G_n(r))=\G_n(r')$, $g$ induces an isomorphism from $\Delta^r$ to $\Delta^{r'}$. 
    This shows \ref{orb:iv}. 
    
    \item Assume $n\geq 4$. By \ref{orb:iv}, we may take $\tAlt_n(q)=\Delta^r$ with $r=(M,\ell)$. 
    Note that $\G$ is proper, and any automorphism of $\G$ fixing $r$ induces an automorphism of $\Delta^r$. 
    
    By \eqref{dist}, a core vertex $N$ lies in $\G_n(r)$ if and only if $M\cap N=\{0\}$. 
    For such an $N$ and any $h\in\Q(N)$, we have $d_\G(r,(N,h))=n-1$. 
    Take core vertices $M_2,N_2\in \G_n(r)$ and $\ell_2\in \Q(M_2)$, $h_2\in \Q(N_2)$. 
    Let $x=(M_2,\ell_2)$ and $y=(N_2,h_2)$. 
    The ordered pairs $(r,x)$ and $(r,y)$ satisfy \eqref{aut:a}, 
    and applying Lemma~\ref{lem:aut}, we have an automorphism fixing $r$ and sending $M_2$ to $N_2$. 
    This shows the core vertices in $\Delta^r$ lie in the same orbit. 

    By \eqref{dist}, if a labelled vertex $(N,h)$ lies in $\G_n(r)$, then $\dim (M\cap N)=1$. 
    Let $x,y$ be any two labelled vertices in $\G_n(r)$. 
    The ordered pairs $(r,x)$ and $(r,y)$ satisfy \eqref{aut:a}, 
    and applying Lemma~\ref{lem:aut}, we have an automorphism fixing $r$ and sending $x$ to $y$. 
    This shows the labelled vertices in $\Delta^r$ lie in the same orbit. 
 
    By Lemma~\ref{lem:cor}\ref{cor:iii} and Lemma~\ref{lem:lab}\ref{lab:iii}, in the graph $\Delta^r$, core vertices and labelled vertices have non-isomorphic local graphs. 
    Hence they cannot lie in the same orbit. 
    We obtain the two orbits of $\Delta^r$. 

    By Theorem~\ref{thm:tDn}, the graph $\G$ has the same intersection numbers as $\D_n(q)$. 
    Then Lemma~\ref{lem:ary}\ref{ary:iii} implies that $|V(\Delta^r)|=|\G_n(r)|=q^{\binom{n}{2}}$. 
    Let $\C$ be the core graph of $\G$, which is isomorphic to $\D_m(q)$. 
    The core vertices in $\G_n(r)$ are exactly the vertices $N$ of $\C$ with $d_{\C}(M,N)=m$, whose number is $q^{\binom{n-1}{2}}$ by Lemma~\ref{lem:ary}\ref{ary:iii}. 
    This shows \ref{orb:v}.
\end{enumerate}
\end{proof}

\begin{proof}[Proof of Theorem~\ref{thm:main}]
Theorem~\ref{thm:tDn} implies that $\tD_n(q)$ has the same intersection numbers as $\D_{n}(q)$. 
The result follows from Lemma~\ref{lem:ary}\ref{ary:i}, \ref{ary:ii} and Theorem~\ref{thm:orb}. 
\end{proof}

\section*{Acknowledgement}
Zheng-Jiang Xia is supported by the National Natural Science Foundation of China (No.~12371338).
Jack H. Koolen is supported by the National Natural Science Foundation of China
 (No. 12471335) and the Anhui Initiative in Quantum Information Technologies (No. AHY150000).

\end{document}